\documentclass[reqno,10pt]{amsart}
\usepackage[mathscr]{eucal}
\usepackage{amsmath}	
\usepackage{amssymb}	
\usepackage{amsthm}
\usepackage{booktabs}
\usepackage{amsfonts}
\usepackage{rotating}
\usepackage{latexsym}
\usepackage{mathrsfs}
\usepackage{tabularx}
\usepackage{pict2e}
\usepackage{float}   
\usepackage{graphicx}
\usepackage{placeins}
\usepackage{marvosym}
\usepackage{wasysym}
\usepackage[all]{xy}
\usepackage[colorlinks=true, citecolor=blue, urlcolor=blue, linkcolor=blue]{hyperref}

\theoremstyle{plain}
\newtheorem{thm}{Theorem}[section]
\newtheorem{lem}[thm]{Lemma}
\newtheorem{prop}[thm]{Proposition}
\newtheorem{cor}[thm]{Corollary}
\newtheorem{conj}[thm]{Conjecture}
\newtheorem{quest}[thm]{Question}
\theoremstyle{definition}
\newtheorem{defn}[thm]{Definition}
\newtheorem{rem}[thm]{Remark}

\newtheorem{setup}{Set-up}

\makeatletter
\@namedef{subjclassname@2020}{%
  \textup{2020} Mathematics Subject Classification}
\def\@tocline#1#2#3#4#5#6#7{\relax
  \ifnum #1>\c@tocdepth % then omit
  \else
    \par \addpenalty\@secpenalty\addvspace{#2}%
    \begingroup \hyphenpenalty\@M
    \@ifempty{#4}{%
      \@tempdima\csname r@tocindent\number#1\endcsname\relax
    }{%
      \@tempdima#4\relax
    }%
    \parindent\z@ \leftskip#3\relax \advance\leftskip\@tempdima\relax
    \rightskip\@pnumwidth plus4em \parfillskip-\@pnumwidth
    #5\leavevmode\hskip-\@tempdima
      \ifcase #1
       \or\or \hskip 1em \or \hskip 2em \else \hskip 3em \fi%
      #6\nobreak\relax
    \dotfill\hbox to\@pnumwidth{\@tocpagenum{#7}}\par
    \nobreak
    \endgroup
  \fi}
\makeatother

\newcommand{\C}{\mathbb{C}}
\newcommand{\Z}{\mathbb{Z}}
\newcommand{\PB}{\mathbb{P}}
\newcommand{\CO}{\mathcal{O}}
\newcommand{\DC}{\mathrm{D}^{{\rm b}}}
\newcommand{\T}{\mathcal{T}}

\newcommand{\B}{\mathcal{B}}
\newcommand{\W}{\mathcal{W}}
\newcommand{\HH}{\mathcal{H}}
\newcommand{\gen}[2]{\langle #1\rangle_{#2}}
\newcommand{\Coh}{\mathrm{Coh}}

\newcommand{\cl}[1]{\langle #1\rangle}
\newcommand{\Hom}{\mathrm{Hom}}
\newcommand{\Ext}{\mathrm{Ext}}
\newcommand{\End}{\mathrm{End}}
\newcommand{\im}{\mathrm{im}\,}
\newcommand{\coker}{\mathrm{coker}\,}
\newcommand{\Cone}{\mathrm{Cone}}
\newcommand{\Filt}{\mathrm{Filt}}
\newcommand{\Pic}{\mathrm{Pic}}
\newcommand{\lev}{\mathrm{lev}}
\newcommand{\OSpec}{\mathrm{OSpec}\,}
\newcommand{\udim}{\mathrm{Udim}\,}
\newcommand{\rdim}{\mathrm{Rdim}\,}

\def\tritime{\text{\Clocklogo}}

\numberwithin{equation}{section}

\begin{document}

\title{On the unboundedness of Orlov Spectra}

\author{Shihao Ma}
\author{Yuqi Tu}
\author{Song Yang}

\address{Center for Applied Mathematics and KL-AAGDM, Tianjin University, Weijin Road 92, Tianjin 300072, P. R. China}%
\email{shma@tju.edu.cn, yqt@tju.edu.cn, syangmath@tju.edu.cn}

\begin{abstract}
We prove that the Orlov spectrum is unbounded for every smooth projective variety of dimension at least two and every smooth projective curve of genus at least two. This answers a question of Orlov.
As an application, we show that every Hirzebruch surface gives a counterexample to a conjecture of Ballard--Favero--Katzarkov.
\end{abstract}

\date{\today}

\subjclass[2020]{Primary 14F08, 18G80.}
\keywords{Derived category, Orlov spectrum, generation time, level}

\maketitle

%=================================================================================================

\section{Introduction}

The Orlov spectrum is a fundamental invariant of triangulated categories, introduced by Orlov in \cite{Orl09}, building on work of Bondal--Van den Bergh \cite{BVdB03} and Rouquier \cite{Rou08}.
It is the set of generation times of all strong generators.
Its minimum is called the {\it Rouquier dimension} and its supremum is called the {\it ultimate dimension} of a triangulated category.

Let $X$ be a smooth complex quasi-projective variety and let $\DC(X)$ be the bounded derived category of coherent sheaves on $X$. We denote by $\OSpec X$ the Orlov spectrum of $\DC(X)$.
In \cite{Rou08}, Rouquier proved that $\dim X \leq \rdim X\leq 2\dim X$. 
In \cite{Orl09}, Orlov showed that the spectrum of a smooth affine curve is $\{1\}$, $\OSpec \PB^{1}=\{1,2\}$ and the Orlov spectrum of a smooth projective curve of positive genus strictly contains $\{1,2\}$.
However, whether the ultimate dimension is finite or not is widely open.
In loc. cit., Orlov proposed the following question.

\begin{quest}[{\cite[Question 12]{Orl09}}]\label{Orolv-quest}
Is the Orlov spectrum of a smooth quasi-projective scheme bounded?
\end{quest}

In \cite{BFK12}, Ballard--Favero--Katzarkov proved that the Orlov spectrum of an elliptic curve is $\{1,2,3,4\}$. 
As far as we know, the Orlov spectrum has not been completely described for any other smooth projective variety.
For a smooth projective curve $C$ of genus $g\geq2$, Pirozhkov \cite{Pir25} proved that the direct sum of a non-zero vector bundle and a non-zero torsion sheaf has generation time at most $96g+3$. 
A sheaf on $C$ splits as the sum of its torsion subsheaf and a vector bundle and a torsion sheaf cannot be a strong generator. 
Thus, every coherent sheaf on $C$ of finite generation time greater than $96g+3$ is a vector bundle. 
For any smooth projective variety of positive dimension, except $\PB^{1}$ and elliptic curves, we give a general construction of vector bundles that are strong generators with prescribed lower bound generation times.
Using this construction, the main result of this paper gives a negative answer to Question \ref{Orolv-quest} for smooth projective varieties.
More precisely, we have:

\begin{thm}\label{mainthm}
Let $X$ be a smooth projective variety of dimension $d\geq1$.
If $d\geq2$, or if $d=1$ and the genus $g(X)\geq2$, then the Orlov spectrum $\OSpec X$ is unbounded.
\end{thm}

Similarly, we can show that the Orlov spectrum of every smooth projective curve of genus at least two is equal to the interval $[1, +\infty)$ and that of $\PB^{n}$ ($n\geq 2$) is equal to the interval $[n, +\infty)$.
Since the Orlov spectrum of a point is $\{0\}$, by Theorem \ref{mainthm}, the only smooth projective varieties having bounded Orlov spectrum are points, the projective line and elliptic curves.
On the other hand, for the boundedness of Orlov spectra, Ballard--Favero--Katzarkov proposed the following conjecture.

\begin{conj}[{\cite[Conjecture 5.22]{BFK12}}]\label{BFK-conj}
Let $\mathcal{T}=\langle \mathscr{A},\mathscr{B}\rangle$ be a semi-orthogonal decomposition of a triangulated category. 
If $\mathscr{A}$ and $\mathscr{B}$ have finite ultimate dimension, then the ultimate dimension of $\mathcal{T}$ is also finite.
\end{conj}

As an application of Theorem \ref{mainthm}, we obtain the following:

\begin{cor}\label{main-app}
Conjecture \ref{BFK-conj} fails for Hirzebruch surfaces.
\end{cor}

This corollary gives a concrete counterexample to Conjecture \ref{BFK-conj}.
As a matter of fact, by Theorem \ref{mainthm}, Conjecture \ref{BFK-conj} fails for every smooth projective variety of dimension at least two satisfying its hypotheses.

The structure of this paper is organized as follows.
In Section \ref{prelim-sect}, we  review some basic facts on the generation time of a strong generator, the Orlov spectrum of a triangulated category and the level of an object.
Section \ref{main-tech-sect} introduces a general construction of vector bundles that are strong generators with prescribed lower bound generation times.
In Section \ref{maththm-proof}, we prove Theorem \ref{mainthm} by using the construction in Section \ref{main-tech-sect}.
Section \ref{BFK-counter-sect} gives a concrete counterexample to a conjecture of Ballard--Favero--Katzarkov.
In Appendix \ref{appendix-Fil-sh}, we provide a brief review of filtered objects and sheaves that are used in Section \ref{main-tech-sect}.

\subsection*{Acknowledgments}
The authors thank Pieter Belmans for his interest in this work and for sharing his manuscript \cite{Bel26}. 
This work is partially supported by the National Natural Science Foundation of China (No. 12171351).

\subsection*{AI Declaration}
The authors used GPT as an auxiliary tool to explore and refine the mathematical arguments.
All AI-generated suggestions were verified and revised by the authors.
The authors wrote the manuscript and take full responsibility for the mathematical correctness and content of the work.

%===============================================================================
\section{Preliminaries}\label{prelim-sect}

In this section, we review some basic facts on the generation time of a strong generator, the Orlov spectrum of a triangulated category and the level of an object. 
We follow some of the notation in \cite{BF12,BFK12}, which differs slightly from that in \cite{Rou08,Orl09}.

Let $\T$ be a triangulated $\C$-linear category and let $\mathscr{S}_{1}$ and $\mathscr{S}_{2}$ be two full subcategories of $\T$. 
We use $\mathscr{S}_{1} \ast \mathscr{S}_{2}$ to denote the full subcategory of $\T$ consisting of objects $B$ fitting into a distinguished triangle
$$
\xymatrix@C=0.5cm{
M_{1} \ar[r] & B \ar[r] & M_{2} \ar[r] & M_{1}[1]
}
$$
with $M_{1}\in \mathscr{S}_{1}$ and $M_{2}\in \mathscr{S}_{2}$.

Let $\mathscr{S}$ be a full subcategory of $\T$. 
Denote by $\langle \mathscr{S} \rangle$ the smallest full subcategory of $\T$ containing $\mathscr{S}$ that is closed under isomorphisms, finite direct sums, direct summands and shifts. 
In \cite{BVdB03}, Bondal--Van den Bergh introduced the operation $\diamond$ on full subcategories $\mathscr{S}_{1}$ and $\mathscr{S}_{2}$ of $\T$  closed under finite direct sums and shifts by
$$
\mathscr{S}_{1} \diamond \mathscr{S}_{2}:=\langle\mathscr{S}_{1} \ast \mathscr{S}_{2}\rangle,
$$
and showed that $\diamond$ is associative \cite[Lemma 2.2.1]{BVdB03}. 
Set $\langle \mathscr{S} \rangle_{0}:=\langle \mathscr{S} \rangle$ and inductively define
$$
\langle \mathscr{S} \rangle_{n}:=\langle \mathscr{S} \rangle_{n-1} \diamond \langle \mathscr{S} \rangle,
\;\;
\langle \mathscr{S} \rangle_{\infty}:= \bigcup_{n\geq 0} \langle \mathscr{S} \rangle_{n}.
$$
It follows that
$$
\langle \mathscr{S} \rangle_{n} \diamond \langle \mathscr{S} \rangle_{m} =\langle \mathscr{S} \rangle_{n+m+1}.
$$

\begin{defn}
Let $G$ be an object of $\T$. If there exists an integer $n\geq 0$ such that $\langle G \rangle_{n}=\T$, we set
$$
\tritime_{\T}(G):=\min  \{n \geq 0 \mid \langle G \rangle_{n}= \T\};
$$
otherwise, we set $\tritime_{\T}(G):=\infty$. 
We call $\tritime_{\T}(G)$ the {\it generation time} of $G$ in $\T$. 
When $\tritime_{\T}(G)$ is finite, we say that $G$ is a {\it strong generator} of $\T$.
\end{defn}

\begin{rem}
When no confusion arises, we use $\tritime(G)$ to denote the generation time. 
We also use $\OSpec X$, $\rdim X$ and $\udim X$ to denote the Orlov spectrum, Rouquier dimension and ultimate dimension of $\DC(X)$, respectively, where $X$ is a smooth complex quasi-projective variety.
\end{rem}

We will use the following special case of \cite[Theorem 4]{Orl09}:

\begin{prop}
Let $X$ be a smooth projective variety of dimension $d$ and let $L$ be a very ample line bundle on $X$. 
Then $\bigoplus_{i=0}^{d}L^{i}$ is a classical generator of $\DC(X)$, that is,
\begin{equation}\label{ample-eq}
\gen{\CO_{X},L,\cdots,L^{d}}{\infty}=\DC(X).
\end{equation}
In particular, $\bigoplus_{i=0}^{d}L^{i}$ is a strong generator of $\DC(X)$.
\end{prop}

We also use the notion of the level of one object with respect to another.

\begin{defn}
The {\it level} of $E\in\T$ with respect to an object $G\in\T$ is defined by
$$
\lev_{G}(E):=\min\{ n\geq 0 \mid E \in \gen{G}{n}\}.
$$
If $E\notin \gen{G}{\infty}$, we denote $\lev_{G}(E)=\infty$.
\end{defn}

Finally, for lower bounds, it is convenient to postpone taking direct summands until the final step.
Fix an object $G$ and let $\B_{0}$ consist of all finite direct sums of shifts of $G$, including the zero object.
For $j\geq 0$, let $\B_{j}$ be the $(j+1)$-fold product of $\B_{0}$ under the operation $\ast$. 
Then, we have $\gen{G}{j}=\cl{\B_{j}}$ and for $a,b\geq 0$ we have
\begin{equation}\label{join-eq}
\B_{a}\ast\B_{b}=\B_{a+b+1}.
\end{equation}
To see how direct summands enter, we consider a triangle  $\xymatrix@C=0.3cm{
U \ar[r] & Z \ar[r] & V \ar[r] & U[1]
}$
with $U\in\cl{\B_{a}}$ and $V\in\cl{\B_{b}}$. 
Each $\B_{j}$ is closed under shifts and finite direct sums, so we may choose complements $U^{\prime},V^{\prime}$ such that $U\oplus U^{\prime}\in\B_{a}$ and $V\oplus V^{\prime}\in\B_{b}$. 
Adding split triangles gives a triangle
$$
\xymatrix@C=0.5cm{
U\oplus U^{\prime} 
\ar[r] & 
Z\oplus U^{\prime}\oplus V^{\prime}
\ar[r] & 
V\oplus V^{\prime}
\ar[r] & (U\oplus U^{\prime})[1].
}
$$
Hence $Z$ is a direct summand of an object in $\B_{a}\ast\B_{b}$, giving $\cl{\B_{a}}\diamond\cl{\B_{b}}=\cl{\B_{a}\ast\B_{b}}$. 
The remaining assertions in \eqref{join-eq} follow by induction.

We will use both factorizations $\B_{j+1}=\B_{j}\ast\B_{0}=\B_{0}\ast\B_{j}$. 
Rotating the corresponding triangles gives two presentations of each $Y\in\B_{j+1}$,
$$
Y\simeq\Cone(P\rightarrow U)\simeq\Cone(U^{\prime}\rightarrow P'),
\;\;
P,P'\in\B_{0},\; U,U^{\prime}\in\B_{j},
$$
obtained by grouping the same factors in different ways.

\begin{rem}
If $G$ is a classical generator and $E$ is a strong generator, by \eqref{join-eq}, we have
$$
\tritime(G)+1\leq
\bigl(\lev_{G}(E)+1\bigr)\bigl(\tritime(E)+1\bigr).
$$
In particular, by \cite[Lemma 2.6]{BF12}, if $\rdim \T<\infty$, then every classical generator is a strong generator. 
Thus, every classical generator on a smooth variety is a strong generator.
\end{rem}

%===========================================================

\section{Alternating extensions}\label{main-tech-sect}

This section prepares for the proof of Theorem \ref{mainthm} by giving a general construction of vector bundles that are strong generators with prescribed lower bound generation times.

\begin{setup}\label{set-up-label}
We fix the notation, data and assumptions used throughout this section. 
Let $X$ be a smooth projective variety of dimension $\geq 1$.
\begin{enumerate}
\item[(i)] Fix $n\geq 0$.
Let $S_{0},\cdots,S_{n}=F$ be vector bundles on $X$ and $\Lambda$ a finite set of vector bundles on $X$. 
We assume that all vector bundles in $\{S_{0},\cdots,S_{n}\}\cup\Lambda$ are pairwise non-isomorphic and have scalar endomorphisms. 
We further assume that there are no non-zero morphisms between distinct vector bundles in this set, except possibly morphisms from $F$ to members of $\Lambda$. 
More precisely, for every $D\in\Lambda$, we assume that
\begin{equation}\label{inc-eq}
\Hom(F,D)=0
\; \textrm{ or } \; 
\Hom(F,D)=\C\iota_{D},
\end{equation}
where $\iota_{D}:F\hookrightarrow D$ is an inclusion.

\item[(ii)] Suppose $n\geq 1$. 
For each $1\leq j\leq n$, choose a non-split extension
\begin{equation}\label{edge-eq}
\xymatrix@C=0.5cm{
0\ar[r] & P_{j} \ar[r] & E_{j} \ar[r] & Q_{j} \ar[r] & 0,
}
\end{equation}
where $(P_{j},Q_{j})=(S_{j},S_{j-1})$ if $j\equiv n\pmod 2$ and $(P_{j},Q_{j})=(S_{j-1},S_{j})$ otherwise. 
Let $e_{j}\in \Ext^{1}(Q_{j},P_{j})$ denote the class of the extension \eqref{edge-eq}.
Thus, each bundle $S_{j}$ ($1\leq j<n$) appears twice—either twice as a subbundle or twice as a quotient—and in particular, by Set-up \ref{set-up-label} (i), no $P_{j}$ is isomorphic to any $Q_{k}$. 
Note that $P_{n}=F$ and $Q_{n}=S_{n-1}$.
We impose the following additional condition on the final extension: for every $D\in\Lambda$ with $\Hom(F,D)\neq 0$, the pushout of \eqref{edge-eq} for $j=n$ along $\iota_{D}$ is non-split; equivalently,
\begin{equation}\label{push-eq}
(\iota_{D})_{\ast}e_{n}\neq 0
\; \textrm{in}\; 
\Ext^{1}(S_{n-1},D).
\end{equation}
\end{enumerate}
\end{setup}

Following Appendix \ref{appendix-Fil-sh}, we denote by $\Sigma$ a collection of non-zero objects of $\Coh(X)$ and by $\Filt(\Sigma)$ the full subcategory of sheaves admitting a finite filtration with factors in $\Sigma$. 
Under Set-up \ref{set-up-label}, define
\begin{align}
G=G_{n}&:=S_{0}\oplus\bigoplus_{j=1}^{n}E_{j} \oplus\bigoplus_{D\in\Lambda}D, \label{chainG-eq}\\
\W_{j}&:=\Filt\bigl(
\Lambda\cup\{S_{0},\cdots,S_{j}\}
\cup\{E_{j+1},\cdots,E_{n}\}
\bigr)
\;  (0\leq j\leq n).
\label{W-j-eq}
\end{align}
Each $\W_{j}$ is closed under extensions. 
Moreover, refining filtration factors isomorphic to $E_{j+1}$ via \eqref{edge-eq} yields $\W_{j}\subset\W_{j+1}$, for $0\leq j < n$. 
Since extensions of locally free sheaves are locally free, every sheaf in $\W_{n}$ is locally free.

Let $\B_{j}$ denote the subcategories associated to $G$ in Section \ref{prelim-sect}. 
We have the following proposition.

\begin{prop}\label{chain-prop}
For $0\leq j\leq n$, the following hold:
\begin{enumerate}
\item[(1)] $S_{j}\in\gen{G}{j}$; and
\item[(2)] $\HH^{q}(Y)\in\W_{j}$ for every $Y\in\B_{j}$ and $q\in\Z$.
\end{enumerate}
Moreover, if $F$ and the members of $\Lambda$ classically generate $\DC(X)$, then $G$ is a strong generator of $\DC(X)$ and $\lev_{G}(\CO_{x})\geq n+1$ for every closed point $x\in X$. 
Here $\CO_{x}$ is the skyscraper sheaf.
\end{prop}

\begin{proof}
For the first statement, it follows from \eqref{chainG-eq} that $S_{0}$ and each of $E_{1},\cdots,E_{n}$ are direct summands of $G$. 
If $S_{j-1}\in\gen{G}{j-1}$, then \eqref{edge-eq} gives $S_{j}\in\gen{G}{j}$.
Thus, (1) holds.

To prove (2), we first determine the morphisms among the filtration factors appearing in \eqref{W-j-eq}.
\begin{enumerate}
\item[(i)] For each $1\leq j\leq n$ and $0\leq a\leq n$, the inclusion $P_{j}\hookrightarrow E_{j}$ and the quotient $E_{j}\twoheadrightarrow Q_{j}$ induce isomorphisms
\begin{equation}\label{hom-edge-eq}
\Hom(S_{a},P_{j})\simeq\Hom(S_{a},E_{j})
\; \textrm{ and } \;
\Hom(Q_{j},S_{a})\simeq\Hom(E_{j},S_{a}).
\end{equation}
Indeed, $\Hom(S_{a},Q_{j})=0$ unless $S_{a}=Q_{j}$ and $\Hom(P_{j},S_{a})=0$ unless $S_{a}=P_{j}$. 
Applying $\Hom(S_{a},-)$ and $\Hom(-,S_{a})$ to \eqref{edge-eq}, we see that in either exceptional case the connecting homomorphism sends the identity to $\pm e_{j}\neq 0$, so it is injective; this gives \eqref{hom-edge-eq}.

\item[(ii)] Next, let $f:E_{j}\rightarrow E_{k}$ be a morphism. 
Since $\Hom(P_{j},Q_{k})=0$, applying $\Hom(P_{j},-)$ and $\Hom(-,Q_{k})$ to \eqref{edge-eq} yields
$$
\Hom(P_{j},P_{k})\simeq\Hom(P_{j},E_{k})
\;\textrm{ and }\;
\Hom(Q_{j},Q_{k})\simeq\Hom(E_{j},Q_{k}).
$$
Thus, the compositions $P_{j}\hookrightarrow E_{j}\xrightarrow{f}E_{k}$ and $E_{j}\xrightarrow{f}E_{k}\twoheadrightarrow Q_{k}$ uniquely determine morphisms $u:P_{j}\rightarrow P_{k}$ and $v:Q_{j}\rightarrow Q_{k}$, giving a commutative diagram
$$
\xymatrix@C=0.5cm{
0 \ar[r] & P_{j} \ar[r] \ar[d]_{u}
& E_{j} \ar[r] \ar[d]_{f}
& Q_{j} \ar[r] \ar[d]^{v}
& 0 \\
0 \ar[r] & P_{k} \ar[r]
& E_{k} \ar[r]
& Q_{k} \ar[r]
& 0.
}
$$
Since $\Hom(Q_{j},P_{k})=0$, $f$ is uniquely determined by the pair $(u,v)$.
By the functoriality of extensions, pushing out $e_{j}$ along $u$ and pulling back $e_{k}$ along $v$, we get 
$
u_{\ast}e_{j}=v^{\ast}e_{k}
\;\; \textrm{in}\; 
\Ext^{1}(Q_{j},P_{k}).
$
We consider two cases:
\begin{itemize}
\item If $j\neq k$, at least one of $u$ and $v$ is zero since the ordered pairs $(P_{j},Q_{j})$ and $(P_{k},Q_{k})$ are distinct. 
By Set-up \ref{set-up-label} (i), any non-zero morphism between isomorphic members of our collection is an isomorphism.
Since $e_{j}\neq 0$ and $e_{k}\neq 0$, the equality $u_{\ast}e_{j}=v^{\ast}e_{k}$ forces the other morphism to vanish as well.
\item If $j=k$, scalar endomorphisms on $P_{j}$ and $Q_{j}$ imply that $u$ and $v$ are scalar multiplications. 
Since $e_{j}\neq 0$, the equality $u_{\ast}e_{j}=v^{\ast}e_{j}$ forces these scalars to coincide.
\end{itemize}
Hence, we have
\begin{equation}\label{hom-EE-eq}
\Hom(E_{j},E_{k})=
\begin{cases}
\C, & j=k,\\
0, & j\neq k.
\end{cases}
\end{equation}

\item[(iii)] Finally, let $D\in\Lambda$. 
By assumption, $\Hom(D,E_{j})=0$ and $\Hom(E_{j},D)=0$ unless $P_{j}\simeq F$, which happens only for $j=n$. 
For $j=n$, applying $\Hom(-,D)$ to the $n$-th extension and using \eqref{inc-eq} and \eqref{push-eq} gives
\begin{align*}
\Hom(E_{n},D)
&\simeq
\ker\bigl(
\Hom(F,D)\xrightarrow{\,u\mapsto u_{\ast}e_{n}\,}
\Ext^{1}(S_{n-1},D)
\bigr)
=0.
\end{align*}
Thus, we get
\begin{equation}\label{hom-ED-eq}
\Hom(D,E_{j})=\Hom(E_{j},D)=0
\;\; (D\in\Lambda,\ 1\leq j\leq n).
\end{equation}
\end{enumerate}

We now prove (2) by induction on $j$. 
For $j=0$, $\B_{0}$ consists of finite direct sums of shifts of $G$ (including the zero object), so every cohomology sheaf of an object in $\B_{0}$ is a direct summand of a finite direct sum of summands of $G$. 
The claim follows from \eqref{chainG-eq}.

Now let $0\leq j<n$ and assume the claim holds for $\B_{j}$. 
By the two cone presentations of $\B_{j+1}$ in Section \ref{prelim-sect}, it suffices to consider morphisms between objects with cohomology sheaves in $\W_{j}$, one of which is a finite direct sum of copies of $G$. 
After choosing the direction of the morphism so that the kernel and cokernel computations take place in either $\Coh(X)$ or its opposite abelian category, we recall that for a morphism $f:U\rightarrow V$ in the derived category, the cohomology sheaves of its cone sit in short exact sequences
\begin{equation}\label{cone-eq}
\xymatrix@C=0.5cm{
0 
\ar[r] & 
\coker\HH^{q}(f)
\ar[r] & 
\HH^{q}(\Cone f)
\ar[r] & 
\ker\HH^{q+1}(f)
\ar[r] & 
0.
}
\end{equation}
Since $\W_{j+1}$ is extension-closed, it suffices to show that the kernels and cokernels of the relevant morphisms lie in $\W_{j+1}$.
More precisely, the inductive step reduces to the two cases: (a) $G^{\oplus b}\rightarrow Y$ if $S_{j+1}=Q_{j+1}$, $Y\in\W_{j}$;
(b) $Y\rightarrow G^{\oplus b}$ if $S_{j+1}=P_{j+1}$, $Y\in\W_{j}$.
In the second case, passing to the opposite abelian category reverses exact sequences and swaps kernels and cokernels while leaving the filtration classes $\W_{i}$ unchanged. 
In either case, it suffices to treat a morphism
$
f:G^{\oplus b}\longrightarrow Y
$
in the appropriate abelian category, where $S_{j+1}$ is a quotient of $E_{j+1}$.

Decompose $G^{\oplus b}=R\oplus T$, where $R$ is the direct sum of all copies of $D\in\Lambda$ and $E_{k}$ with $k\geq j+2$ and $T$ is the direct sum of the remaining summands. 
Refining the extensions in $T$ via \eqref{edge-eq} gives
$
T\in\Filt(\{S_{0},\ldots,S_{j+1}\}).
$
Consider first the restriction $u:=f|_{R}:R\rightarrow Y$.  
By \eqref{hom-edge-eq}, \eqref{hom-EE-eq} and \eqref{hom-ED-eq}, since the filtration factors of $Y$ lie in
$$
\Lambda\cup\{S_{0},\ldots,S_{j}\}
\cup\{E_{j+1},\ldots,E_{n}\},
$$
every morphism from a filtration factor of $R$ to a filtration factor of $Y$ is zero or an isomorphism.
In particular, no factor of $E_{k}$ ($k\geq j+2$) lies in $\{S_{0},\ldots,S_{j}\}$ and no exceptional morphisms from $F$ to $\Lambda$ arise here. 
By Lemma \ref{filt-lemma}, we obtain
\begin{equation}\label{kernel-u-eq}
\ker u,\ \coker u\in\W_{j}.
\end{equation}

Next, the morphism $f$ induces a morphism $\bar{v}:T\rightarrow\coker u$.
By \eqref{kernel-u-eq}, we know that $\bar{v}(T)\in\W_{j}\subset\W_{j+1}$.
We claim that every morphism from a filtration factor of $T$ to a defining factor of $\W_{j+1}$, namely
$$
\Lambda\cup\{S_{0},\ldots,S_{j+1}\}
\cup\{E_{j+2},\ldots,E_{n}\},
$$
is either zero or an isomorphism. 
The initial Hom assumptions cover the factors in $\Lambda$ and among $S_{0},\ldots,S_{j+1}$.
If $j+1<n$, no source factor is $F$, so no exceptional morphisms from $F$ to $\Lambda$ occur; moreover, among the remaining factors, only $E_{j+2}$ can share a filtration factor with $\{S_{0},\ldots,S_{j+1}\}$. 
By alternation, $S_{j+1}$ is a quotient of $E_{j+2}$ in the working abelian category, so \eqref{hom-edge-eq} yields
$
\Hom(S_{j+1},E_{j+2})=0,
$
and the same argument gives vanishing for all other morphisms from factors of $T$ to the remaining extension bundles.
If $j+1=n$, there are no remaining extension bundles and we are working in the opposite abelian category; the required vanishing for $S_{n}=F$ and $D\in\Lambda$ is $\Hom_{\Coh(X)}(D,F)=0$, which holds by assumption. 
Applying Lemma \ref{filt-lemma} once more gives
\begin{equation}\label{kernel-v-eq}
\ker\bar{v},\ \coker\bar{v}\in\W_{j+1}.
\end{equation}

Finally, by the standard kernel--cokernel exact sequences for $G^{\oplus b}=R\oplus T$, 
we have $\coker f\simeq\coker\bar{v}$ and a short exact sequence
$$
\xymatrix@C=0.5cm{
0 
\ar[r] & 
\ker u
\ar[r] & 
\ker f
\ar[r] & 
\ker \bar{v}
\ar[r] & 
0.
}
$$
Combining this with \eqref{kernel-u-eq} and \eqref{kernel-v-eq} and using that $\W_{j+1}$ is extension-closed, we have $ \ker f,\ \coker f\in\W_{j+1}$.
By \eqref{cone-eq}, this completes the induction and proves (2).

For the final statements. Let $Z\in \gen{G}{n}=\langle \B_{n}\rangle$. Since $\langle \B_{n}\rangle$ is closed under shifts and finite direct sums, we have $Z$ is a direct summand of some $Y\in \B_{n}$. 
By (2), we derive $\HH^{q}(Y)\in \W_{n}$ and thus it is locally free.
As a direct summand of $\HH^{q}(Y)$, the sheaf $\HH^{q}(Z)$ is also locally free.
Since $\dim X>0$, no skyscraper sheaf $\CO_{x}$ at a closed point $x\in X$ is locally free.
Thus, we obtain $\CO_{x}\notin\gen{G}{n}$ and hence
$
\lev_{G}(\CO_{x})\geq n+1.
$

Lastly, suppose $F$ and the members of $\Lambda$ classically generate $\DC(X)$. 
Since $F=S_{n}\in\gen{G}{n}$ and each $D\in\Lambda$ is a direct summand of $G$, it follows that $G$ classically generates $\DC(X)$ as well. 
By the strong generation criterion in Section \ref{prelim-sect}, $G$ is a strong generator.
\end{proof}

\section{Proof of the main theorem}\label{maththm-proof}

This section is devoted to the proof of Theorem \ref{mainthm}.
More precisely, we derive the following stronger form:

\begin{thm}\label{mainthm-v2}
Let $X$ be a smooth projective variety of dimension $d\geq1$.
Suppose that $d\geq2$, or that $d=1$ and $X$ has genus $g\geq2$.
Then, for every integer $n\geq0$, there exists a strong generator $G_{n}$ of $\DC(X)$ such that
\begin{equation}\label{main-eq}
 n+1\leq\lev_{G_{n}}(\CO_{x})\leq\tritime(G_{n})<\infty,
\end{equation}
where $x\in X$ is a closed point.
In particular, the Orlov spectrum $\OSpec X$ is unbounded.
\end{thm}

The proof of Theorem \ref{mainthm-v2} is divided into two cases: (i) curves; (ii) varieties of dimension at least two. 
To prove Theorem \ref{mainthm-v2}, we use the construction in Section \ref{main-tech-sect} and follow Set-up \ref{set-up-label}. 

\subsection{Proof of Theorem \ref{mainthm-v2}: curves}
Let $C$ be a smooth projective curve of genus $g\geq2$ and $Z\subset C$ a nonempty finite set of closed points. 
We will attain the lower bound in \eqref{main-eq} simultaneously at all points of $Z$.

Set $S_{n}=F$ and $\Lambda=\{D_{x}\mid x\in Z\}$, where
\begin{equation}\label{curve-data-eq}
F=\CO_{C},\;\;D_{x}=\CO_{C}(x),\;\; \xymatrix@C=0.5cm{0\ar[r] & F\ar[r]^{\iota_{x}\;\;} & D_{x}\ar[r] &  \CO_{x}\ar[r] & 0}.
\end{equation}
Then, we have $\Hom(F,D_{x})=\C$ and $D_{x}$ are pairwise non-isomorphic for distinct points $x\in Z$.

For $j<n$, if $j\equiv n\pmod 2$, we choose general line bundles $S_{j}$ of degree zero; otherwise, we choose line bundles of degree one. 
To apply Proposition \ref{chain-prop}, we will verify that these choices yield precisely the morphisms required in \eqref{inc-eq}.
Note that any non-zero morphism between line bundles of the same degree is an isomorphism. 
Moreover, a line bundle of degree zero admits a non-zero morphism to one of degree one if and only if their quotient admits a non-zero section. 
Since the effective locus in $\Pic^{1}(C)$ is the Abel image of $C$ and has dimension $1<g$, choosing each $S_{j}$ successively only requires avoiding finitely many points together with translates of the Abel image or its inverse. 
Consequently, the only non-zero morphisms between distinct members of the resulting family are scalar multiples of the maps $\iota_{x}$.

In \eqref{edge-eq}, we have $\deg P_{j}=0$ and $\deg Q_{j}=1$, so $\Hom(Q_{j},P_{j})=0$ and Riemann--Roch Theorem gives $\dim\Ext^{1}(Q_{j},P_{j})=g$. 
Suppose that $n\geq 1$ and set $J=S_{n-1}$.
Since $\Ext^{1}(J,\CO_{x})=0$, applying $\Hom(J,-)$ to \eqref{curve-data-eq}, we get
\begin{equation}\label{restrict-eq}
\Ext^{1}(J,F)\xrightarrow{(\iota_{x})_{\ast}}\Ext^{1}(J,D_{x})\rightarrow 0.
\end{equation}
Since $J$ and $D_x$ are non-isomorphic line bundles of degree one, by Riemann--Roch Theorem, we get $\dim\Ext^{1}(J,D_{x})=g-1>0$.
Since $Z$ is finite and each kernel is a proper linear subspace, we may choose $e_{n}$ outside the union of the kernels in \eqref{restrict-eq} over $x\in Z$.
It follows that \eqref{push-eq} holds for every $x\in Z$. 
For each earlier extension, choose any non-zero class and if $n=0$, no extensions need to be chosen.

Note that each $E_{j}$ is stable of rank two and degree one. 
In fact, any destabilizing line subbundle would have degree at least one, so its composition with $E_{j}\rightarrow Q_{j}$ would be non-trivial and thus an isomorphism.
This contradicts the non-splitting of \eqref{edge-eq}.
It remains to check generation. 
Fix a point $p\in Z$. 
By \eqref{curve-data-eq}, $\gen{F,D_p}{\infty}$ contains $\CO_{p}$.
By the short exact sequences
$$
\xymatrix@C=0.5cm{
0\ar[r] & \CO_{C}((a-1)p)\ar[r] &\CO_{C}(ap)
\ar[r] &  \CO_{p}\ar[r] & 0}, 
\;\;a\geq1,
$$
inductively, it follows that $\gen{F,D_{p}}{\infty}$ contains $\CO_{C}(ap)$ for all $a\geq0$.
Since $\CO_{C}(ap)$ is very ample for $a\geq 2g+1$, by \eqref{ample-eq}, we deduce that $\gen{F,D_{p}}{\infty}=\DC(C)$.

We denote by $G_{n}(Z)$ the bundle in \eqref{chainG-eq} and set $G=G_{n}(Z)$. 
By Proposition \ref{chain-prop}, we deduce that $G$ is a strong generator satisfying \eqref{main-eq}. 
For each closed point $x\in Z$, since $D_{x}$ is a summand of $G$, by \eqref{curve-data-eq}, we have
$$
n+1\leq\lev_{G}(\CO_{x})\leq\lev_{G}(F)+1\leq n+1.
$$
Thus, we have $\lev_{G}(F)=n$ and $\lev_{G}(\CO_{x})=n+1$ for every closed point $x\in Z$.

In summary, we set $G_{n}=G_{n}(Z)$ which is a direct sum of bundles of rank at most two.
Then, by \eqref{main-eq}, 
we have $\tritime(G_{n})\geq n+1$.
This yields that Theorem \ref{mainthm-v2} holds for curves of genus at least two.

\subsection{Proof of Theorem \ref{mainthm-v2}: varieties of dimension at least two}
Let $X$ be a smooth projective variety of dimension $d\geq 2$.
Let us fix a very ample line bundle $L$ on $X$.
By \eqref{ample-eq}, it is sufficient to realize $\CO_{X},L,\cdots,L^{d}$ as quotients $D_{i}/F$. 
Here $D_{i}$ and $F$ are as in Set-up \ref{set-up-label}. 
To control the morphisms between these vector bundles simultaneously, we construct them as kernels of restrictions of a single morphism.

Fix $n\geq0$ and set
$$
U_{j}:=\CO_{X}^{\oplus(d+1)}\;(0\leq j\leq n),\;\;
\mathcal{P}:=\bigoplus_{j=0}^{n} U_{j}\oplus\bigoplus_{i=0}^{d} L^{i},\;\;B:=L^{N}\, (N\in \Z_{>0}).
$$
For $N\gg0$, by Serre duality and Serre vanishing, we have
\begin{equation}\label{van-eq}
\Ext^{k}(B,L^{i})\simeq H^{d-k}(X,\omega_{X}\otimes L^{N-i})^{\vee}=0
\end{equation}
for $k=0,1,\ 0\leq i\leq d$.
Here $d\geq2$ implies that $d-k>0$ for both $k=0$ and $k=1$.

\begin{lem}\label{lem:rows}
For $N\gg0$, a general morphism $\rho:\mathcal{P}\rightarrow B$ restricts to each $U_{j}$ as a surjection and induces an injection
\begin{equation}\label{ind-eq}
H^{0}(\rho): H^{0}(X,\mathcal{P})\hookrightarrow H^{0}(X,B).
\end{equation}
\end{lem}

\begin{proof}
Let us fix $0\leq j\leq n$. 
For each closed point $x\in X$, since  $B=L^{N}$ is globally generated, the vanishing of $\rho|_{U_{j}}$ at $x$ imposes $d+1$ independent linear conditions on $\Hom(\mathcal{P},B)$. 
Hence, the incidence variety
$$
I_{j}:=\{ (\rho,x) \in \Hom(\mathcal{P},B)\times X  \mid \rho|_{U_{j}}(x)=0 \}
$$
has dimension strictly less than $\dim\Hom(\mathcal{P},B)$; since $X$ is projective, its projection to $\Hom(\mathcal{P},B)$ is closed.
Excluding these images for the finitely many indices $j$ establishes the first assertion.

For the second assertion, we choose $N\gg 0$ such that
$$
\min_{0\leq i\leq d}h^{0}(X,L^{N-i})>\dim \PB (H^{0}(X,\mathcal{P})).
$$
Given $0\neq v\in H^{0}(X,\mathcal{P})$, we choose a non-zero component of $v$ in some $L^{i}$ and take $i=0$ for a trivial summand of some $U_{j}$.
Since $X$ is integral, multiplication by this component embeds $H^{0}(X,L^{N-i})$ into $H^{0}(X,B)$. 
Varying only the corresponding entry of $\rho$, it follows that 
$$
{\rm codim}\{\rho\mid\rho v=0\} \geq h^{0}(X,L^{N-i})>\dim\PB (H^{0}(X,\mathcal{P})).
$$
Thus, the incidence variety of pairs $(\rho,[v])$ with $\rho v=0$ again projects onto a proper closed subset of $\Hom(\mathcal{P},B)$.
Outside this subset, $H^{0}(\rho)$ is injective.
\end{proof}

Next, we choose $N$ such that \eqref{van-eq} and Lemma \ref{lem:rows} hold and fix $\rho$ as in Lemma \ref{lem:rows}. 
For $R=U_{j}$ or $R=U_{n}\oplus L^{i}$, set $\rho_{R}=\rho|_{R}$ and $K_{R}=\ker\rho_{R}$. 
Since each $\rho_{R}$ is surjective, every $K_{R}$ is a vector bundle. 
Set $\Lambda:=\{D_{0},\cdots,D_{d}\}$, where
\begin{equation}\label{higher-data-eq}
S_{j}=K_{U_{j}},\;\;F=S_{n} \;\textrm{ and }\;D_{i}=K_{U_{n}\oplus L^{i}}.
\end{equation}
Since $\rho_{U_{n}}$ is surjective, projection onto $L^{i}$ induces a short exact sequence
\begin{equation}\label{cok-eq}
\xymatrix@C=0.5cm{
0\ar[r]&
F
\ar[r]^{\iota_{i}} &
D_{i}
\ar[r]&
L^{i}
\ar[r]&
0.}
\end{equation}

Now we show that these data satisfy the hypothesis in Set-up \ref{set-up-label}. 
For this, we first determine the morphisms among the kernels. 
For any two summands $R$ and $V$ of the form $U_{j}$ or $U_{n}\oplus L^{i}$, by \eqref{van-eq}, 
we get $\Hom(B,V)=\Ext^{1}(B,V)=0$. 
Applying $\Hom(-,V)$ to the short exact sequence
$\xymatrix@C=0.5cm{0\ar[r] & K_{R}\ar[r] &  R\ar[r]^{\rho_{R}} & B\ar[r] & 0}$, we have an isomorphism
$$
\Hom(R,V)\xrightarrow{\ \simeq\ }\Hom(K_{R},V).
$$
Moreover, every morphism $R\rightarrow\mathcal{P}$ annihilated by $\rho$ is zero, since it vanishes on global sections by \eqref{ind-eq} and $R$ is globally generated. 
Specifically, for any morphism $u: R\rightarrow V$ and $p\in\End(R)$, we obtain
\begin{equation}\label{comparison-eq}
\rho_{V} \circ u=\rho_{R}\circ p\;\Longleftrightarrow\;
u=p\;\text{as morphisms }R\rightarrow\mathcal{P}.
\end{equation}
Given any morphism $K_{R}\rightarrow K_{V}$, we compose it with $K_{V}\hookrightarrow V$ and extend uniquely to $u: R\rightarrow V$. 
Since $\rho_{V}\circ u$ vanishes on $K_{R}$, it factors through an endomorphism of $B$.
Thus, we deduce that $\rho_{V}\circ u=\lambda \rho_{R}$ for some $\lambda\in\C$. 
Applying \eqref{comparison-eq} to $p=\lambda\,\mathrm{id}_{R}$, it yields that $u$ is the inclusion $R\hookrightarrow\mathcal{P}$ scaled by $\lambda$. 
In particular, $u\neq 0$ forces $R\subset V$ inside $\mathcal{P}$. 
Hence, we have $\End(K_{R})=\C$ and for $R\neq V$, we get
$$
\Hom(K_{R},K_{V})=
\begin{cases}
\C\iota_{i} & R=U_{n},\ V=U_{n}\oplus L^{i},\\
0 & \text{otherwise}.
\end{cases}
$$
Therefore, we have shown that the vector bundles in \eqref{higher-data-eq} are pairwise non-isomorphic.

By \eqref{chainG-eq}, we know no extensions are needed for $n=0$.
We may assume $n\geq 1$.
We will construct extension classes such that they are non-trivial under the pushouts in \eqref{push-eq}. 
We fix $R$ and choose $V$ such that $R\cap V=0$ inside $\mathcal{P}$.
Applying $\Hom(K_{R},-)$ to
$
\xymatrix@C=0.5cm{
0\ar[r]& K_{V}\ar[r]& V\ar[r]^{\rho_{V}}& B\ar[r]&0},
$ 
we get a connecting morphism 
$$
\partial_{V}:\Hom(K_{R},B)\longrightarrow\Ext^{1}(K_{R},K_{V}).
$$
We claim that $\partial_{V}$ induces an injection
\begin{equation}\label{connecting-eq}
\Phi_{V}:\End(R)/\C\,\mathrm{id}_{R}\hookrightarrow\Ext^{1}(K_{R},K_{V}),
\;\;[p] \longmapsto \partial_{V}\bigl((\rho_{R}\circ p)|_{K_{R}}\bigr).
\end{equation}
In fact, scalar endomorphisms are mapped to zero. 
Conversely, if $\Phi_{V}([p])=0$, then the restriction of $\rho_{R}\circ p$ to $K_R$ lifts to a morphism $K_{R}\rightarrow V$, which extends uniquely to $u: R\rightarrow V$. 
Since $\rho_{R}\circ p-\rho_{V}\circ u$ vanishes on $K_{R}$ and it factors through an endomorphism of $B$, we have
$$
\rho_{V}\circ u=\rho_{R} \circ(p-\lambda\,\mathrm{id}_{R})
\;\;\text{for some }\lambda\in\C.
$$
By \eqref{comparison-eq}, $p-\lambda\mathrm{id}_{R}$ takes values in $R\cap V=0$, this proves \eqref{connecting-eq}.

For each index $j$ in \eqref{edge-eq}, set $Q_{j}=K_{R}$ and $P_{j}=K_{V}$,
where $R$ and $V$ are distinct coordinate summands among the $U_{j}$.
Let $p\in\End(R)$ be the projection onto the first coordinate, viewed as an idempotent endomorphism of $R$. 
Since $p$ is not scalar, 
$e_{j}=\Phi_{V}([p])$ is non-zero.

If $n>0$, the final extension has $R=U_{n-1}$ and $V=U_{n}$. The inclusion $U_{n}\hookrightarrow U_{n}\oplus L^{i}$ induces $\iota_{i}$ on the kernels and the identity on the quotient $B$. 
By naturality of
the connecting morphisms, we obtain a commutative diagram
$$
\xymatrix@C=3cm{
\End(R)/\C\,\mathrm{id}_{R} \ar[r]^{\Phi_{U_{n}}}\ar@{=}[d]
& \Ext^{1}(S_{n-1},F)\ar[d]^{(\iota_{i})_{\ast}}\\
\End(R)/\C\,\mathrm{id}_{R}
\ar[r]_{\Phi_{U_{n}\oplus L^{i}}}
& \Ext^{1}(S_{n-1},D_{i}).
}
$$
Since $R\cap(U_{n}\oplus L^i)=0$, the bottom map is injective by \eqref{connecting-eq}. Therefore, we obtain $(\iota_i)_{\ast}e_{n}=\Phi_{U_{n} \oplus L^{i}}([p])\neq 0$ for every $i$, as required in \eqref{push-eq}.

In summary, by \eqref{cok-eq} and \eqref{ample-eq}, we have
$$
\DC(X)=\gen{\CO_{X},L,\cdots,L^d}{\infty}
\subset\gen{F,D_{0},\cdots,D_{d}}{\infty}\subset\DC(X).
$$
By Proposition \ref{chain-prop}, we get \eqref{main-eq}. 
By \eqref{higher-data-eq} and \eqref{edge-eq}, the ranks of $S_{j},D_i,E_j$ are $d,d+1,2d$, respectively.
Thus, every summand in \eqref{chainG-eq} has rank at most $2d$. 
Letting $n\rightarrow\infty$, it follows that the ultimate dimension $\udim X=\infty$.
This proves that Theorem \ref{mainthm-v2} holds for varieties of dimension at least two.

%=====================================================================================

\section{Application}
\label{BFK-counter-sect}

In this section, as an application of Theorem \ref{mainthm}, we prove Corollary \ref{main-app}, i.e. Conjecture \ref{BFK-conj} fails for Hirzebruch surfaces.
More precisely, we obtain the following.

\begin{cor}
Let $\mathbb{F}_{m}=\PB_{\PB^{1}}(\CO\oplus\CO(m))$ be a Hirzebruch surface, $m\geq0$. 
Then, there is a
semi-orthogonal decomposition $\DC(\mathbb{F}_{m})=\langle\mathscr{A},\mathscr{B} \rangle$ with
$$
\udim \mathscr{A}=\udim \mathscr{B}=2.
$$
In particular, Conjecture \ref{BFK-conj} fails for $\mathbb{F}_{m}$.
\end{cor}

\begin{proof}
Let $\rho: \mathbb{F}_{m} \rightarrow \PB^{1}$ be the natural projection.
By Orlov's projective bundle formula \cite[Theorem 2.6]{Orl93}, we have a semi-orthogonal decomposition 
$$
 \DC(\mathbb{F}_{m})=
 \bigl\langle
\underbrace{\rho^{\ast}\DC(\PB^{1})}_{\mathscr{A}}, \underbrace{\rho^{\ast}\DC(\PB^{1})\otimes \CO_{\rho}(1)}_{\mathscr{B}}
 \bigr\rangle,
$$
where $\CO_{\rho}(1)$ is the Grothendieck tautological line bundle.
Thus, we have $\mathscr{A} \cong \DC(\PB^{1})$ and $\mathscr{B} \cong \DC(\PB^{1})$. 
By \cite[Proposition 15]{Orl09}, $\OSpec \PB^{1}=\{1,2\}$.
Hence, we have 
$
\OSpec \mathscr{A}=\OSpec \mathscr{B}=\OSpec \PB^{1}=\{1,2\}.
$
By Theorem \ref{mainthm}, the ultimate dimension $\udim \mathbb{F}_{m}=\infty$.
Thus, Conjecture \ref{BFK-conj} fails for all Hirzebruch surfaces.
\end{proof}

\begin{rem}
Let $C$ be an elliptic curve and  $\mathcal{E}$ a rank-two vector bundle on $C$. 
Let $\rho: X=\PB_C(\mathcal{E})\rightarrow C$ be the natural projection.
By Orlov’s projective bundle
formula, we have a semi-orthogonal decomposition
$
 \DC(X)=\langle \rho^{\ast}\DC(C), \rho^{\ast}\DC(C)\otimes \CO_{\rho}(1) \rangle,
$
where $\CO_{\rho}(1)$ is the Grothendieck tautological line bundle.
By \cite[Theorem 6.6]{BFK12},
$\OSpec C=\{1,2,3,4\}$.
Thus, we have
$$
\udim \rho^{\ast}\DC(C)=\udim  \rho^{\ast}\DC(C)\otimes \CO_{\rho}(1)=\udim C=4.
$$
Hence, Theorem \ref{mainthm} yields that Conjecture \ref{BFK-conj} fails for all ruled surfaces over elliptic curves.
\end{rem}

\begin{rem}
Consider the Kronecker quiver  $0\to1$ with three arrows. 
Let $\mathcal{K}$ be the
category of finite-dimensional representations of  the Kronecker quiver. 
Then, we have $\DC(\mathcal{K})\cong \langle \CO_{\PB^{2}}, \CO_{\PB^{2}}(1)\rangle \subset \DC(\PB^{2})$.
Hence, we get $\udim \langle \CO_{\PB^{2}}\rangle=0=\udim \langle \CO_{\PB^{2}}(1)\rangle$.
Using a similar idea as in the proof of Theorem \ref{mainthm-v2}, we can show that $\udim \DC(\mathcal{K})=+\infty$.
Therefore, this also gives a counterexample to Conjecture \ref{BFK-conj}.
After the first version was posted on arXiv, by adapting the filtration argument in Proposition \ref{chain-prop}, Belmans \cite{Bel26} showed that the Orlov spectrum of every wild acyclic quiver is unbounded.
\end{rem}

%==============================================

\appendix

\section{Filtered sheaves}\label{appendix-Fil-sh}
Let $\mathcal{A}$ be an abelian category, and let $\Sigma$ and $\Gamma$ be two collections of nontrivial objects of $\mathcal{A}$, considered up to isomorphism. 
We use $\Filt(\Sigma)$ to denote the full subcategory of objects admitting a finite filtration whose successive quotients lie in $\Sigma$; the empty filtration yields the zero object. 
By splicing filtrations, it follows that $\Filt(\Sigma)$ is closed under extensions.

In the following variant of Ringel's argument in \cite[Section 1]{Rin76}, the source and target are filtered using potentially different sets of factors; see also \cite[Proof of Lemma 3.6]{Pir25}.

\begin{lem}\label{filt-lemma}
Suppose that every morphism from an object of $\Sigma$ to an object of $\Gamma$ is either zero or an isomorphism. 
Then, for any morphism $f: U\rightarrow V$ with $U\in\Filt(\Sigma)$ and $V\in\Filt(\Gamma)$, we have
$$
 \ker f\in\Filt(\Sigma),\;\;
 \im f\in\Filt(\Sigma\cap\Gamma)\;\textrm{ and }\;
 \coker f\in\Filt(\Gamma).
$$
\end{lem}

\begin{proof}
Fix finite filtrations of $U$ and $V$ with factors in $\Sigma$ and
$\Gamma$, respectively.
We argue by induction on the length of the filtration of $U$. 
The case $U=0$ is immediate. 
Otherwise, let $U_{1}$ be the first non-zero term of the filtration of $U$ and put $g=f|_{U_{1}}$.

If $g\neq 0$, let $j$ be the smallest index such that $\im\,g\subset V_{j}$. 
The composite $U_{1}\rightarrow V_{j}\rightarrow V_{j}/V_{j-1}$ is non-zero and hence an isomorphism. 
Consequently, $g$ is a monomorphism, $\im\,g\in\Sigma\cap\Gamma$ and
$
V_{j}=V_{j-1}\oplus\im\,g.
$
The filtration induced on $V/\im\,g$ therefore omits precisely the factor $V_{j}/V_{j-1}$. In particular, the three conclusions hold for $g$, as they do trivially when $g=0$.

Consider now the induced morphism $\bar f: U/U_{1}\rightarrow V/\im\,g$.
Since $f^{-1}(\im\,g)=U_{1}+\ker f$ and $U_{1}\cap\ker f=\ker g$, we
obtain isomorphisms
$$
\ker\bar{f}\simeq\ker f/\ker g,\;\;
\im\,\bar{f}\simeq\im\,f/\im\,g
\; \textrm{ and }\;
\coker\,\bar{f}\simeq\coker\,f.
$$
Applying the induction hypothesis to $\bar{f}$ and using extension closure gives all three statements for $f$.
\end{proof}

\begin{defn}
Two sheaves are \emph{orthogonal in degree zero} if both $\Hom$
groups between them vanish.   
\end{defn}

Suppose that $X$ is a smooth projective variety
and the objects in $\Sigma$ are coherent sheaves on $X$ with scalar endomorphisms that are pairwise orthogonal in degree zero. 
Setting $\Gamma=\Sigma$ in Lemma \ref{filt-lemma} shows that $\Filt(\Sigma)$ is an abelian subcategory of $\Coh(X)$ with the induced exact structure. 
Let $T\subset S$ be a non-zero subobject in $\Filt(\Sigma)$, where $S\in\Sigma$. 
Choose a filtration
$
0=T_{0}\subset T_{1}\subset\cdots\subset T_{m}=T
$
with successive quotients in $\Sigma$. 
Since $T_{1}\neq0$, the composition $T_{1}\hookrightarrow T\hookrightarrow S$ is non-zero. 
By assumption, this morphism is an isomorphism. 
Thus, $T=S$, showing that every object of $\Sigma$ is simple in $\Filt(\Sigma)$. 
As a result, the defining filtrations are composition series.
In particular, the category $\Filt(\Sigma)$ has finite length.

Finally, for a morphism $f=(u,v): R\oplus T\rightarrow Y$ in an abelian category, let $\bar{v}: T\rightarrow\coker\,u$ be the composite of $v$ with the quotient map $Y\rightarrow\coker\,u$. 
Projection onto $T$ yields
$$
\xymatrix@C=0.5cm{
 0
 \ar[r]& 
 \ker u
 \ar[r]&
 \ker f
\ar[r]&
\ker\bar{v}
\ar[r]& 0
 }\;\textrm{ and }\;
\coker\,f\simeq\coker\,\bar{v}.
$$
In fact, we apply the Snake Lemma to the morphism of short exact
sequences from 
$
\xymatrix@C=0.5cm{
0\ar[r]& R\ar[r]& R\oplus T\ar[r]& T\ar[r]& 0}
$ 
to
$
\xymatrix@C=0.5cm{
0\ar[r]& Y\ar[r]^{\mathrm{id}}&
Y\ar[r]& 0\ar[r]& 0}$ 
given by $u$, $f$ and $0$ on the three terms; the connecting morphism is $\bar{v}$ up to sign.

%%%%%%%%%%%%%%%%%%%%%%%%%%%%%%%%%%%%%%%%%

\end{document}